\documentclass[11pt,a4paper]{article}
\usepackage[margin=1in]{geometry}
\usepackage{amsmath,amssymb,amsthm}
\usepackage[numbers]{natbib}
\usepackage[hidelinks]{hyperref}
\hypersetup{pdftitle={Sharp entropic uncertainty relation for four quadratures},
  pdfauthor={Ren Hu, Pan Lian, Desheng Yu}}

\theoremstyle{plain}
\newtheorem{theorem}{Theorem}

\newtheorem{corollary}{Corollary}
\newtheorem{lemma}{Lemma}
\theoremstyle{definition}

\newtheorem{remark}{Remark}
\newtheorem{example}{Example}
\newenvironment{pf}{\begin{proof}}{\end{proof}}

\newcommand{\R}{\mathbb R}
\newcommand{\RP}{\mathbb{RP}}
\newcommand{\T}{\mathsf T}
\newcommand{\dd}{\,\mathrm d}
\newcommand{\SL}{\mathrm{SL}}
\newcommand{\e}{\mathrm e}
\newcommand{\ii}{\mathrm i}

\title{Sharp entropic uncertainty relation for four quadratures}

\author{%
  \href{https://orcid.org/0000-0002-9675-782X}{Ren Hu}$^{1,2}$,
  \href{https://orcid.org/0000-0003-4649-6497}{Pan Lian}$^{3}$\thanks{Corresponding author: \href{mailto:panlian@tjnu.edu.cn}{panlian@tjnu.edu.cn}.},
  and \href{https://orcid.org/0009-0005-8656-7415}{Desheng Yu}$^{3}$\\[0.6em]
  \parbox{0.97\textwidth}{\centering\small
    $^{1}$School of Computing and Information Technology, Great Bay University,
    University Road No.~16, Dongguan 523000, China\\
    $^{2}$Tsinghua Shenzhen International Graduate School, Tsinghua University,
    518055, Shenzhen, Guangdong, P.R. China\\
    $^{3}$School of Mathematical Sciences, Tianjin Normal University,
    Binshui No.~393, Tianjin 300387, China}}
\date{}

\begin{document}
\maketitle

\begin{abstract}
In this letter, we establish  sharp Shannon entropic uncertainty relation for four arbitrary one-dimensional quadratures. The optimal lower bound is determined  and the extremal behavior is characterized for states of finite second moments. As consequences, we obtain the corresponding sharp result for four linear canonical transforms and a counterexample to an entropic uncertainty conjecture of Hertz and Cerf.
\end{abstract}


\section{Introduction}

The entropic uncertainty principle for position and momentum goes back to Hirschman \cite{Hirschman1957}. Its sharp form was established independently by Bia{\l}ynicki-Birula and Mycielski \cite{BBM1975} and by Beckner \cite{Beckner1975}, with Gaussians as extremizers. Extensions to arbitrary linear combinations of position and momentum were studied by Huang and by Hertz, Vanbever and Cerf \cite{Huang2011,HertzVanbeverCerf2018}. For two one-dimensional quadratures, the sharp constant depends only on the determinant of their coefficient vectors.

For more than two observables, much less is known.  Kechrimparis and Weigert proposed an entropic uncertainty relation for equally spaced quadratures in \cite[Section 3. (72)]{KechrimparisWeigert2018}. Only some very  special cases were established in \cite{ChenLian2022}.  In 2019, Hertz and Cerf formulated several conjectures for general families of continuous observables in \cite{HertzCerf2019}. We focus here on their Conjecture 3. In the one-mode setting, it concerns quadratures
\[
    R_j=a_jQ+b_jP,\qquad j=1,\ldots,m,
\]
where  $Q$ and $P$ are the canonical position and momentum operators on $L^2(\R)$ with $[Q,P]=\ii \,I$. Let $\mathbf a=(a_1,\ldots,a_m)^{\T}$, $\mathbf b=(b_1,\ldots,b_m)^{\T}$, and $H_{v_j}$ denote the entropy of the quadrature with coefficient vector $v_j=(a_j,b_j)^{\T}$. The conjecture states that
\begin{equation}\label{eq:HC-conjecture}
    \sum_{j=1}^m H_{v_j}(f)
    \geq
    \frac m2\log\!\left(
        \frac{2\pi \e}{m}|\mathbf a\wedge\mathbf b|
    \right),
\end{equation}
where \[|\mathbf a\wedge\mathbf b|^2=\sum_{1\leq i<j\leq m}(a_i b_j-a_j b_i)^2.\] Since $[R_{j}, R_{k}]=\ii (a_{j}b_{k}-a_{k}b_{j})I$, the quantity $|\mathbf a\wedge\mathbf b|$ combines all pairwise commutators into a single invariant, which is  elegant and thus attracts a lot of interest.
 
In this letter, we determine the exact entropy infimum and the corresponding sharp constant for four arbitrary quadratures. The constant depends on the configuration of the four directions, and the equality and non-attainment cases are completely characterized for states of finite second moments. For four distinct directions the infimum is attained by a pure Gaussian, whereas degenerate configurations may lead either to non-attainment or to an infimum equal to \(-\infty\). As a consequence, the sharp constant yields a counterexample to the conjecture \eqref{eq:HC-conjecture} of Hertz and Cerf.

\section{Quadratures and Gaussian equality}

For a normalized $f\in L^2(\R)$, let $p_v^f$ be the probability density of $R_v$ in the state $f$. The associated differential entropy is defined by
\[
    H_v(f)=-\int_{\R}p_v^f(x)\log p_v^f(x)\dd x,
\]
when the integral is finite. Recall that for nonparallel $v,w\in\R^2$, the sharp pairwise entropic uncertainty inequality is
\begin{equation}\label{eq:pair}
    H_v(f)+H_w(f)
    \geq
    \log  \bigl(\pi \e\,|v\wedge w|\bigr),
\end{equation}
where $|v\wedge w|=|\det(v,w)|$, see  \cite{Beckner1975,Huang2011,HertzVanbeverCerf2018}.

Let $\Gamma>0$ be real symmetric with $\det\Gamma=1/4$, and let $f_\Gamma$ be the centered pure Gaussian with covariance $\Gamma$. Then
\begin{equation}\label{eq:gaussian-entropy}
    H_v(f_\Gamma)
    =\frac12\log \bigl(2\pi \e\,\|v\|_\Gamma^2\bigr),
\end{equation}
where $\|v\|_\Gamma=(v^{\T}\Gamma v)^{1/2}$. The Gram determinant identity (or the Lagrange identity) gives
\begin{equation*}\label{eq:lagrange}
    \|v\|_\Gamma^2\|w\|_\Gamma^2
    -\bigl(v^{\T}\Gamma w\bigr)^2
    =\frac14|v\wedge w|^2,
\end{equation*}
Together with \eqref{eq:gaussian-entropy}, this shows that  $f_\Gamma$ attains equality  in \eqref{eq:pair}  if and only if
\begin{equation*}\label{eq:orthogonality}
    v^{\T}\Gamma w=0.
\end{equation*}

We shall also use the classification of the equality cases of the two-quadrature inequality, established in \cite{OzaydinPrzebinda2004}.

\begin{lemma}\label{lem:pair-equality}
Let $v,w\in\R^2$ be nonparallel, and let the normalized $f\in L^2(\R)$ satisfy $\int_{\R}x^2p_v^f(x)\dd x<\infty$ and $\int_{\R}x^2p_w^f(x)\dd x<\infty$. Equality holds in \eqref{eq:pair} if and only if, up to a constant phase,
\[
    f=D(q,p)f_\Gamma,
\]
 where  \[(D(q,p)g)(x)=\exp \bigl(\ii p(x-q/2)\bigr)g(x-q),\] for some $(q,p)\in\R^2$ and some $\Gamma>0$ satisfying $\det\Gamma=1/4$ and $v^{\T}\Gamma w=0$.
\end{lemma}

The moment hypothesis implies the integrability hypothesis under which the classification in \cite{OzaydinPrzebinda2004} is stated.  Writing $\delta=\det(v,w)$, the linear canonical transform associated with the matrix with rows $v^{\T}$ and $w^{\T}/\delta$, which lies in $\SL(2,\R)$, produces a wave function $g$ with $|g|^2=p_v^f$ and with $|\widehat g|^2$ a fixed dilation of $p_w^f$; both therefore have finite second moments.  Applying Cauchy-Schwarz to $g$ and to $\widehat g$, any $h\in L^2(\R)$ with a finite second moment satisfies
\[\int_{\R}|h|\leq\bigl(\int_{\R}(1+x^2)^{-1}\dd x\bigr)^{1/2}
\bigl(\int_{\R}(1+x^2)|h|^2\dd x\bigr)^{1/2}<\infty,\]
so that $g$ and $\widehat g$ both lie in $L^1(\R)$.  The same reduction shows that finite second moments in two nonparallel quadratures imply finite second moments in every quadrature.

\section{Main result}

 Let $v_1,\ldots,v_4\in\R^2\setminus\{0\}$, and set
\[
    \Lambda:=\max\bigl\{
    |v_1\wedge v_2|\,|v_3\wedge v_4|,
    |v_1\wedge v_3|\,|v_2\wedge v_4|,
    |v_1\wedge v_4|\,|v_2\wedge v_3|
    \bigr\}.
\]
We denote the projective direction of $v\in\R^2\setminus\{0\}$ by $[v]\in\RP^1$. Suppose that $[v_1],[v_2],[v_3],[v_4]$ are labeled in cyclic order, with repeated directions placed consecutively.  Choosing representatives in a common oriented half-plane, the two-dimensional Pl\"ucker relation gives
\[
    |v_1\wedge v_3|\,|v_2\wedge v_4|
    =
    |v_1\wedge v_2|\,|v_3\wedge v_4|
    +
    |v_1\wedge v_4|\,|v_2\wedge v_3|.
\]
Hence
\[
    \Lambda=|v_1\wedge v_3|\,|v_2\wedge v_4|.
\]
If the four directions are distinct, the crossing pairing $(1,3)(2,4)$ is the unique maximizing pairing.

\begin{theorem}\label{thm:main}
Let $v_1,\ldots,v_4\in\R^2\setminus\{0\}$. If $\Lambda>0$, then every normalized $f\in L^2(\R)$ with finite quadrature entropies satisfies
\begin{equation}\label{eq:main}
    \frac12\sum_{j=1}^4H_{v_j}(f)
    \geq
    \log(\pi \e)+\frac12\log\Lambda,
\end{equation}
where the constant is optimal. If $\Lambda=0$, the infimum is $-\infty$.  This occurs exactly when one projective direction has multiplicity at least three.
\end{theorem}

\begin{pf}
For any partition $(i,j)(k,l)$ of $\{1,2,3,4\}$ into two pairs, using the pairwise inequality \eqref{eq:pair}, we have
\[
    \frac12\sum_{m=1}^4H_{v_m}(f)
    \geq
    \log(\pi \e)
    +\frac12\log \bigl(
        |v_i\wedge v_j|\,|v_k\wedge v_l|
    \bigr).
\]
Taking the largest of the three pairings proves \eqref{eq:main}.

It remains to prove sharpness. Assume  $\Lambda>0$, and label the four projective directions in cyclic order. Thus the crossing pairing $(1,3)(2,4)$ is largest. A  pure Gaussian attains this pairing bound if and only if there exist $\Gamma>0, \det\Gamma=\frac14$ such that
\begin{equation}\label{eq:simultaneous}
    v_1^{\T}\Gamma v_3=0,
    \qquad
    v_2^{\T}\Gamma v_4=0.
\end{equation}
Thus the sharpness problem reduces to a simultaneous orthogonality problem. \medskip

\noindent\emph{Case 1: four distinct directions.}

We first normalize one crossing pair.  Changing the sign of a representative does not affect the entropy or $|v_i\wedge v_j|$, so we may Choose signs so that $\det(v_1,v_3)>0$.  There exists $T\in\SL(2,\R)$ such that
\[
    Tv_1=e_1,
    \qquad
    Tv_3=|v_1\wedge v_3|e_2.
\]
Write $Tv_2=(x_2,y_2)^{\T}$ and $Tv_4=(x_4,y_4)^{\T}.$ Because the four projective directions are cyclically interlaced, the lines $[Tv_2]$ and $[Tv_4]$ lie in different connected components of $\mathbb{RP}^1\setminus\{[e_1],[e_2]\}$.  Hence
\[
    x_2x_4y_2y_4<0.
\]
This sign condition is exactly what is needed to make the second crossing pair orthogonal after the first has been put on the coordinate axes. Set
\[
    t=\frac12\sqrt{-\frac{y_2y_4}{x_2x_4}},
    \qquad
    \widetilde\Gamma
    =
    \begin{pmatrix}
        t&0\\
        0&\dfrac1{4t}
    \end{pmatrix}.
\]
Then
\[
    (Tv_1)^{\mathsf T}\widetilde\Gamma(Tv_3)=0,
    \qquad
    (Tv_2)^{\mathsf T}\widetilde\Gamma(Tv_4)=0.
\]
Returning to the original coordinates with
\[
    \Gamma=T^{\mathsf T}\widetilde\Gamma T
\]
gives $\Gamma>0$, $\det\Gamma=1/4$, and both relations in \eqref{eq:simultaneous}.  The corresponding pure Gaussian therefore attains equality in \eqref{eq:main}.

\medskip \noindent\emph{Case 2: two distinct directions, each occurring twice}

After a common $\SL(2,\R)$ change of coordinates, the two directions are the coordinate axes.  Every covariance
\[
    \Gamma_t=
    \begin{pmatrix}
        t&0\\
        0&\dfrac1{4t}
    \end{pmatrix},
    \qquad t>0,
\]
satisfies \eqref{eq:simultaneous}. \medskip

\noindent\emph{Case 3: multiplicity pattern $(2,1,1)$}

After cyclic relabeling, suppose that $v_1$ and $v_2$ are parallel.  No positive-definite $\Gamma$ can satisfy \eqref{eq:simultaneous}, since the repeated direction would then be $\Gamma$-orthogonal to two nonparallel vectors.  Normalize the directions as
\[
    v_1=\alpha_1e_1,
    \quad
    v_2=\alpha_2e_1,
    \quad
    v_3=\beta e_2,
    \quad
    v_4=(x,y)^{\T},
\]
where $\alpha_1\alpha_2\beta xy\neq0$, and take
\[
    \Gamma_t=
    \begin{pmatrix}
        t&0\\
        0&\dfrac1{4t}
    \end{pmatrix}, \qquad t>0.
\]
A direct computation gives
\begin{equation}\label{eq:squeezing-product}
    \prod_{j=1}^4\|v_j\|_{\Gamma_t}^2
    =
    \alpha_1^2\alpha_2^2\beta^2
    \left(
        \frac{t^2x^2}{4}+\frac{y^2}{16}
    \right)
    \longrightarrow
    \frac{\Lambda^2}{16}, 
    \qquad (t\downarrow0),
\end{equation}
where $\Lambda = |v_1\wedge v_3|\,|v_2\wedge v_4| = |\alpha_1\alpha_2\beta y|.$ By \eqref{eq:gaussian-entropy},
\[
    \frac12\sum_{j=1}^4H_{v_j}(f_{\Gamma_t})
    =
    \log(2\pi \e)
    +
    \frac14\log\!\left(
        \prod_{j=1}^4\|v_j\|_{\Gamma_t}^2
    \right).
\]
Using \eqref{eq:squeezing-product}, the right-hand side converges to
\[
    \log(\pi \e)+\frac12\log\Lambda.
\]
Thus the bound is sharp although it is not simultaneously saturated by a Gaussian with positive definite covariance.

Within the class of normalized states with finite second moments, the infimum is moreover not attained.  Indeed, if equality in \eqref{eq:main} were attained by such a state, then equality would hold in both pairwise inequalities corresponding to the maximizing pairing $(1,3)(2,4)$. The minimizer would be a displaced pure Gaussian with covariance $\Gamma>0$ satisfying
\[
    v_1^{\mathsf T}\Gamma v_3=0,
    \qquad
    v_2^{\mathsf T}\Gamma v_4=0.
\]
Since $v_1\parallel v_2$ while $v_3$ and $v_4$ are nonparallel, this is impossible. Hence no state with finite second moments attains the infimum. \medskip

\noindent\emph{The case $\Lambda=0$.}

If no projective direction occurred at least three times, the four indices could be paired into two nonparallel pairs, so one of the three pairing products would be positive.  Hence $\Lambda=0$ exactly when one projective direction occurs with multiplicity $m\in\{3,4\}$.

Put this direction on the first coordinate axis and take
\[
    \Gamma_t=
    \begin{pmatrix}
        t&0\\
        0&\dfrac1{4t}
    \end{pmatrix},
    \qquad t\downarrow0.
\]
The repeated quadratures have variance of order $t$, while the remaining ones have variance of order $t^{-1}$.  Hence
\[
    \frac12\sum_{j=1}^4H_{v_j}(f_{\Gamma_t})
    =\frac{m-2}{2}\log t+O(1)
    \longrightarrow-\infty.
\]
\end{pf}

\begin{remark} Within the class of states with finite second moments, the proof also describes
the equality cases when $\Lambda>0$.
\begin{itemize}
    \item  For four distinct projective directions, the minimizing states are, up to a constant phase, the displaced pure Gaussians associated with the unique covariance satisfying the two crossing orthogonality conditions.
\item  For multiplicities $(2,2)$ there is a one-parameter family of such covariances.
\item For multiplicities $(2,1,1)$ no state with finite second moments attains the infimum; the squeezed Gaussians in the proof form an extremizing sequence.
\end{itemize}
   
\end{remark}

Let $S=\begin{pmatrix}a&b\\ c&d\end{pmatrix}\in\SL(2,\R)$, and let $\mathcal L_S$ be the linear canonical transform with
\[
    (\mathcal L_Sf)(u)
    =
    \begin{cases}
    \displaystyle
    \frac{e^{-i\pi\operatorname{sgn}(b)/4}}{\sqrt{2\pi|b|}}
    \int_{\R}
    \exp\!\left[\frac{i}{2b}(ax^2-2xu+du^2)\right]f(x)\,dx,
    & b\neq0,\\[1.1em]
    \displaystyle
    |a|^{-1/2}\exp\!\left(\frac{icu^2}{2a}\right)f(u/a),
    & b=0.
    \end{cases}
\]
If
\[
    H_S(f):=-\int_{\R}|\mathcal L_Sf(u)|^2
    \log|\mathcal L_Sf(u)|^2\dd u,
\]
then $H_S(f)=H_{(a,b)^{\T}}(f)$, since $|\mathcal L_Sf|^2$ is the probability density of the quadrature $aQ+bP$.

\begin{corollary}\label{cor:LCT}
Let $S_1,\ldots,S_4\in\SL(2,\R)$, and let $v_j$ be the transpose of the first row of $S_j$.  With $\Lambda$ defined as in Theorem~\ref{thm:main},
\[
    \frac12\sum_{j=1}^4H_{S_j}(f)
    \geq
    \log(\pi \e)+\frac12\log\Lambda
\]
whenever $\Lambda>0$, and the constant is sharp.  If $\Lambda=0$, the infimum is $-\infty$.  Within the class of states with finite second moments, the same alternatives for attainment follow from the proof of Theorem~\ref{thm:main}.
\end{corollary}

As a direct consequence, we show that the conjecture \eqref{eq:HC-conjecture} of Hertz and Cerf  fails for four distinct one-mode quadratures.

\begin{example}
    Take $\theta_1=0,$ $\theta_2=\frac{5\pi}{12},$ $\theta_3=\frac{\pi}{2},$ and $\theta_4=\frac{7\pi}{12}.$ Let $v_j=(\cos\theta_j,\sin\theta_j)^{\T}$.  These four directions are distinct  and
\[
    \Lambda
    =|v_1\wedge v_3|\,|v_2\wedge v_4|
    =\frac12.
\]
Theorem~\ref{thm:main}  gives
\[
    \inf_{\|f\|_2=1}\sum_{j=1}^4H_{v_j}(f)
    =2\log(\pi \e)+\log\frac12.
\]
However, for the same four directions,
\[
    |\mathbf a\wedge\mathbf b|^2
    =\sum_{i<j}\sin^2(\theta_i-\theta_j)
    =\frac{13}{4}.
\]
With $m=4$, \eqref{eq:HC-conjecture} would instead give
\[
    \sum_{j=1}^4H_{v_j}(f)
    \geq
    2\log(\pi \e)+\log\frac{13}{16}.
\]
Since $13/16>1/2$, this contradicts the exact infimum above.
\end{example}

\section*{Data availability statement} No new data were created or analysed in this study.

\end{document}